\documentclass[11pt,leqno]{article}
\usepackage{amsmath,amssymb,amsthm,nicefrac,mathrsfs}
\usepackage[colorlinks]{hyperref}
\usepackage{graphicx}
\usepackage{xcolor} % Recommended
\usepackage[caption=false]{subfig}
\usepackage{float}
\usepackage{tabu}
\usepackage{bbm}
\usepackage{hyperref}
\usepackage{indentfirst}
\usepackage{mathrsfs}
\usepackage{physics}
\usepackage{calc}
\usepackage{lipsum}
\usepackage{verbatim}
\usepackage[a4paper, margin=4cm, footskip=1cm]{geometry}
\usepackage{caption}
\usepackage[T1]{fontenc}
\usepackage{booktabs}
\usepackage{siunitx}
\usepackage{scalerel,stackengine}
\stackMath
\newcommand\reallywidehat[1]{%
	\savestack{\tmpbox}{\stretchto{%
			\scaleto{%
				\scalerel*[\widthof{\ensuremath{#1}}]{\kern-.6pt\bigwedge\kern-.6pt}%
				{\rule[-\textheight/2]{1ex}{\textheight}}%WIDTH-LIMITED BIG WEDGE
			}{\textheight}%
		}{0.5ex}}%
	\stackon[1pt]{#1}{\tmpbox}%
}

\providecommand{\keywords}[1]
{
	\small	
	\textbf{\textit{Keywords---}} #1
}

\newcommand{\Addresses}{{% additional braces for segregating \footnotesize
		\bigskip
		\footnotesize
		\noindent 	NGARTELBAYE GUERNGAR \\
		\textsc{Department of Mathematics, University of North Alabama,
			Florence, AL 35832}\\
		\textit{E-mail address}: \texttt{nguerngar@una.edu}\\
		\textit{URL}: \texttt{\url{https://sites.google.com/view/ngartelbayeguerngar/home}}
		
		\medskip

		\noindent ERKAN NANE \\
		\textsc{Department of Mathematics and Statistics, Auburn University,
			Auburn, AL 36849}\\
		\textit{E-mail address}: \texttt{ezn0001@auburn.edu}\\
		\textit{URL}: \texttt{\url{http://www.auburn.edu/~ezn0001}}
		
		\medskip

}}

\newtheorem{theorem}{Theorem}[section]
\newtheorem{definition}[theorem]{Definition}
\newtheorem{lemma}[theorem]{Lemma}
\newtheorem{proposition}[theorem]{Proposition}

\newtheorem{remark}[theorem]{Remark}
\newtheorem{example}[theorem]{Example}
\numberwithin{equation}{section}

{%

	\begin{enumerate}}%
	{\end{enumerate}
}

\def\be{\begin{equation}}
	\def\ee{\end{equation}}
\def\ba{\begin{aligned}}
	\def\ea{\end{aligned}}
\def\bes{\begin{equation*}}
	\def\ees{\end{equation*}}

\def\bc{\begin{cases}}
	\def\ec{\end{cases}}
\numberwithin{equation}{section}
\everymath{\displaystyle}

\author{Ngartelbaye Guerngar\\
	University of North Alabama\\
	\and Erkan Nane\\ Auburn University\\ 
}
\title{{ Inverse source problem for the space-time fractional diffusion with discrete random noise}	
	\date{}
}

\begin{document}
	\maketitle
	
	%\author[N. Guerngar]{Ngartelbaye Guerngar}
	%\address[Ngartelbaye Guerngar]{\newline
		%Department of Mathematics\newline
		%Auburn University \newline
		%Auburn, Alabama, USA}
	%\email{nzg0017@tigermail.auburn.edu}
	%\urladdr{http://www.}
	
	%\author[{E. Nane}]{Erkan Nane}
	%\address[Erkan Nane]{\newline
		%	Department of Mathematics\newline
		% Auburn University \newline
		%	Auburn, Alabama, USA}
	%\email{ezn0001@auburn.edu}
	%\urladdr{http://www.auburn.edu/~ezn0001}
	
	%\author[{S. Ulusoy}]{Suleyman Ulusoy}
	%\address[ Suleyman Ulusoy]{\newline
		% Department of Mathematics and Natural Sciences\newline
		%American University of Ras Al Khaimah \newline
		%Ras Al Khaimah, UAE}
	%\email{suleyman.ulusoy@aurak.ac.ae}
	%\urladdr{$https://www.researchgate.net/profile/Suleyman_{-}Ulusoy$}
	%\subjclass[2000]{Primary 45K05, 35R30,  65M32; Secondary 35B}
	% 45K05 Integro-partial differential equations
	% 35R30   	Inverse problems(in PDEs)
	% 65M32   	Inverse problems(PDE Initial-BVPs)
	% 35B Qualitative properties of solutions

	%\date{\today}
	
	\begin{abstract}
		\noindent In this article, we study an inverse source problem in a space-time fractional diffusion equation with data given at a fixed time. To remedy the ill-posedness of this problem, we regularize the unstable solution using the  trigonometric method in nonparametric regression associated with the truncated expansion method. We investigate the convergence rate and also discuss numerical approximation of the inverse problem. 
	\end{abstract}
	
	\keywords{Caputo derivative; Fractional Laplacian; Riemann zeta function; Inverse problem;\\  Mittag-Leffler function; Regression.}
	
	%\tableofcontents
	\newpage
	\section{Introduction}
	\indent 
	%Fractional diffusion equations have recently been applied to problems in physics, finance, hydrology and many other areas. Fractional space derivatives are used to model anomalous diffusion or dispersion, where a particle plume spreads at a rate inconsistent with the classical Brownian motion model, and the plume may be asymmetric. When a fractional derivative replaces the second derivative in a diffusion or dispersion model, it leads to enhanced diffusion (also called superdiffusion). Fractional time derivatives are connected with anomalous subdiffusion, where a cloud of particles spreads more slowly than a classical diffusion.
	Fractional diffusion equations, where fractional-order derivatives replace integer-order derivatives, have been widely used to model anomalous transport phenomena in physics, finance, hydrology, and other fields \cite{Cap,Kil,Mis1,Podny}. Fractional spatial derivatives describe anomalous diffusion and dispersion characterized by non-Brownian transport and asymmetric particle spreading. More specifically, replacing the classical second-order spatial derivative with a fractional derivative leads to superdiffusive behavior. On the other hand, fractional time derivatives  account for subdiffusion, are used to model sticking and trapping, a kind of memory effect, where particle spreading occurs more slowly than in classical diffusion \cite{MBSB}.
	
	%Fractional diffusion equations, where fractional-order derivatives replace integer-order derivatives, have been widely used to model anomalous transport processes in physics, finance, hydrology, and related fields. By incorporating nonlocal spatial and temporal effects through fractional derivatives, these models provide a more accurate description of diffusion phenomena than classical equations. In particular, fractional spatial derivatives give rise to superdiffusion, whereas fractional time derivatives account for subdiffusive behavior and memory effects.
	
	In this paper, we study an inverse source problem associated with the following space-time fractional diffusion with Neumann boundary conditions:
	
	\begin{equation}\label{MainEq}
		\begin{cases}
			&\partial_t^\beta u(t, x) +(-\Delta)^{\alpha/2}u(t,x) =F(t,x), ~(t,x)\in (0,T)\times D\\
			& u_x(t, 0) =u_x(t,1)=  0,\\
			& u(0, x) = 0, ~x\in D,
		\end{cases}
	\end{equation}
	where $T > 0$ is a final time, $ 0<\alpha\leq2$ and $D=(0,1)$. 
	$-(-\Delta)^{\alpha/2} $ is the spectrally-defined fractional Laplacian defined below.
	\noindent The fractional-time  derivative considered here is the Caputo fractional derivative of order $0<\beta <1$ and is defined as
	
	\begin{equation}\label{CapDer}
		\partial_t^\beta u(t)= \frac{\partial^\beta u(t)}{\partial t^\beta}:= \frac{1}{\Gamma(1-\beta)}\int_0^t \frac{u'(s)}{(t-s)^\beta}ds,
	\end{equation}
	where $\Gamma(\cdot)$ is the Euler gamma function.
	
	We define the fractional Laplacian $-(-\Delta)^{\alpha/2} $ using the spectral decomposition of the Laplacian as follows: let $(\lambda_p,\phi_p)$ be the eigenpair corresponding to the equation
	\begin{equation}
		\begin{cases}
			&-\phi_p''=\lambda_p \phi_p  \qquad \text{in} \ D\\
			&\phi_p'(0)=\phi_p'(1)=0.
		\end{cases}
	\end{equation}
	A simple calculation shows that   $$\lambda_0=0,\ \phi_0=1$$
	\begin{equation}\label{EigPair}
		\lambda_p=\pi^2p^2 \qquad \text{and} \ \phi_p(x)=\sqrt{2}\cos(\pi p x) \ \text{for} \ p\geq 1. 
	\end{equation}
	For all $p\geq 1,$ the eigenpair $(\lambda_p,\phi_p)$ is such that $0<\lambda_1\leq \lambda_2\leq \cdots\leq \lambda_p\leq \cdots$ and the functions $\{\phi_p\}_{p\ge 0}$ form an orthonormal basis of $L^2(D).$
	Finally, for $0<\alpha\leq 2,$ define the operator $-(-\Delta)^{\alpha/2} $ on $D$ for 
	
	 $f\in\text{Dom}\Big[-(-\Delta)^{\alpha/2}\Big]:=\Bigg\{f=\sum_{p=0}^\infty c_n\phi_p: \sum_{p=1}^\infty c_n^2\lambda_p^\alpha<\infty \Bigg\}$ and  $-(-\Delta)^{\alpha/2}f(x)=-\sum_{p=1}^\infty c_n\lambda_p^{\alpha/2}\phi_p(x).$
	
	Note that when $\beta=1$ and $\alpha=2,$ the fractional derivatives $\partial_t^\beta$ and $-(-\Delta)^{\alpha/2}$ become the first order derivative $\frac{\partial}{\partial t}$ and the Laplacian $\frac{\partial^2}{\partial x^2}$, respectively. In this case, problem \eqref{MainEq} becomes the classical diffusion problem.

	When the source function $F = F (x, t)$ is appropriately specified, problem \eqref{MainEq} is a forward problem. On the other hand, determining the source term $F$ from the value of $u$ at the final time, $u(T,\cdot)=u_T(\cdot)$, constitutes an inverse source problem. To this aim, we further assume that the source function can be split into a product as
	\begin{equation}\label{Source-Prod}
		F = F (x, t)=R(t)f (x),
	\end{equation}
	and the temporal component $R(t)$ is known in advance.
	
	%It is well known that the inverse source problem \eqref{MainEq} is ill-posed in general. In fact, from a small noise
	%of a physical measurement, the corresponding solution may have a large error. This makes the numerical computation troublesome and therefore a regularization is required.
	
	It is well known that the inverse source problem \eqref{MainEq} is generally ill-posed--see Proposition \ref{prop:illposed} for more details. In particular, small perturbations in the measured data may lead to large errors in the reconstructed solution. Consequently, the numerical solution of the problem is highly unstable, and an appropriate regularization is required.

	Inverse source problems have been studied extensively, see for example \cite{SakaYama, Mis5,Nguyen,  TuaNane,WeiWang, ZhangWei, ZX} and the references therein.
	When $\alpha=2,$ the inverse problem for the time-fractional diffusion has been studied by quite a few authors. For example, in \cite{WangZhouWei,ZhangWei,ZX}, the authors studied problem \eqref{MainEq} with a space-dependent source function, ie., $R(t)\equiv1$ in \eqref{Source-Prod}. To regularize the ill-posed solution, they use the Tikhonov and/or a simplified Tikhonov regularization  methods and provided also some numerical examples. In \cite{SakaYama}, the authors studied an inverse problem involving recovering the temporal source term $R(t)$ when the spatial component $f(x)$ is known. They also obtained a Lipschitz stability for $R(t).$
	In \cite{ZhangWei}, the authors used the Fourier truncation method to solve an inverse source problem
	with $R(t) = 1$ in \eqref{Source-Prod} for a one-dimensional problem with special coefficients. Finally, the authors in \cite{TuaNane} studied the inverse source problem \eqref{MainEq} when $\alpha=2$ but did not provide numerical examples to verify the results. 
	
	In this paper, we generalize the results of \cite{TuaNane} to a space-time fractional diffusion framework and provide numerical experiments to support the theoretical results.
	Despite the growing interest in fractional diffusion models, inverse source problems involving space-time fractional diffusion equations remain largely unexplored. To the best of our knowledge, this work is the first to use the truncation method for solving such an inverse source problem and to provide numerical simulations illustrating the effectiveness of the proposed methodology.
	
	%It is well-known that measurements are always given at a discrete set of points and usually contain errors \cite{TuaNane}. When the errors are generated from uncontrollable sources such as wind, rain, humidity, the model is random. In practical situations, the final data-- the function $u_T (x)$-- is a result of experimental measurements and it cannot be observed
	%without errors:
	
	In many experiments, measurements are typically taken at discrete points and are subject to errors \cite{TuaNane}. When the errors are caused by uncontrollable factors, a stochastic model is more appropriate. Since the terminal data $u_T(x)$ are obtained experimentally, they cannot be observed exactly. Hence, the measured data take the form

	\begin{equation*}
		\Tilde{u}_T(x_k)=u_T(x_k)+\epsilon_k, \qquad k=1,\cdots, n,
	\end{equation*}
	where $\epsilon_k$ are unknown mutually independent noises. Note that
	the data set $\Big(\Tilde{u}_T(x_1),\Tilde{u}_T(x_2),\cdots,\Tilde{u}_T(x_n)\Big)$ is a measurement of $\Big(u_T(x_1),u_T(x_2),\cdots,u_T(x_n)\Big)$.
	
	For the remainder of this manuscript, we set $x_k=\frac{2k-1}{2n}, $ and also assume that $\epsilon_k\sim N(0,\sigma_k),$ where $0\leq \sigma_k^2< V_{max}$ for all $k=1,\cdots,n.$ For $\theta>0,$ consider the Sobolev space 
	$$
	H^\theta(D):=\Big\{f\in L^2(D): \norm{f}^2_{H^\theta(D)}:=\sum_{p=1}^\infty p^{2\theta}|\langle f,\phi_p\rangle|^2<\infty\Big\},
	$$
	where $\langle \cdot,\cdot\rangle$ represents the usual inner product on $L^2(D).$ The following class of functions will also play an important role in this article.
	\begin{definition}\label{MtgLfl}
		The Generalized (two-parameter) Mittag-Leffler function is defined by:
		\begin{equation}\label{mtglfr}
			E_{\gamma,\eta}(z)=\sum_{k=0}^{\infty}\frac{z^k}{\Gamma(\gamma k+\eta)}, \ \ z\in\mathbb{C}, \ \ \ \Re (\gamma)>0, \ \ \ \Re (\eta)>0,
		\end{equation}
		where  $\Re(\cdot)$ represents the real part of a complex number.  When $\eta=1$, this function reduces to $E_{\gamma}(\cdot):=E_{\gamma,1}(\cdot),$ the one-parameter Mittag-Leffler function.
	\end{definition}

	%Inverse problems involving the determination of parameters of diffusion equations have been  studied in \cite{CNYY, JR, Mis2, Mis1, Mis5,  TrPeSy, TarSoy,  Mis3, Mis4, ZX}, to name a few.  Of the  time-fractional diffusion equations considered, the determination of a function of the space-dependent source by means of final overdetermination data  was discussed in \cite{Mis5},  the space-dependent diffusion coefficient and the time-fractional order were determined simultaneously in \cite{ CNYY, LiZgJaTo} while  the recovery of the space-dependent potential from the flux measurements taken at a single fixed corresponding to a given set of input sources   was considered in \cite{JR} . The space and time fractional orders were uniquely determined by means of additional data in the space-time fractional diffusion equations in \cite{TrPeSy, TarSoy}.
	%\noindent The novelty with this article is the unique determination of three parameters of a diffusion equation. Additionally, we provide numerical determination of these parameters. Furthermore, the numerical method proposed in this paper is new and could be useful  in the study of  many inverse problems, including those  considered in \cite{TrPeSy, TarSoy}. In fact, our method   greatly improves  the numerical method used in \cite{TrPeSy} and can also provide a numerical solution to the inverse problem studied  in \cite{TarSoy}.  One key purpose of this work is to show that our methods can be used to uniquely determine several parameters associated with space-time fractional diffusion equations.
	
	\section{Main result}
	The following theorem represents our main result in this paper.
	\begin{theorem}\label{MainTh}
		Let $\beta\in(0,1), \ \alpha\in(1,2)$  and $M>0.$ For $k=1,\cdots,n$,  let $\epsilon_k\sim N(0,\sigma_k)$  be independent normal random variables, with $\sigma_k^2<V_{max}$. Suppose that the source term $F(t,x)=R(t)f(x)$ in \eqref{MainEq}. Assume also that there exist $\theta>0, E>0$ and $f\in H^\theta(D)$ such that $\norm{f}_{H^\theta(D)}\leq E.$  Then a regularized function $\title{f}_{n,M}$ for $f$ is given by 
		\begin{equation}\label{ftExpan}
			\tilde{f}_{n,M}(x)=\frac{\frac{1}{n}\sum\limits_{k=1}^n\tilde{u}_T(x_k)}{\int\limits_0^T(T-s)^{\beta-1}R(s)ds}+\sum\limits_{p=1}^M\frac{\frac{1}{n}\sum\limits_{k=1}^n\tilde{u}_T(x_k)}{\int\limits_0^T(T-s)^{\beta-1}E_{\beta,\beta}\big(-\pi^\alpha p^\alpha(T-s)^\beta\big)R(s)ds} \phi_p(x),
		\end{equation}
		where the eigenfunctions $\phi_p$ are defined in Eq.\eqref{EigPair}. Moreover, the following estimate holds:
		\begin{align*}
			\mathbb{E}\norm{\tilde{f}_{n,M}-f}^2_{L^2(D)}&\leq \frac{\beta^2}{R_0^2T^{2\beta}}\Bigg(\frac{V_{max}}{n}+\frac{\zeta^2(\alpha)\norm{R}^2_\infty\norm{f}^2_{L^2(D)}}{2^{2\alpha-1}\pi^{2\alpha}n^{2\alpha}}\Bigg)\\
			&\qquad+\frac{\pi^{2\alpha}}{R_0^2\Big[1-E_{\beta}(-T^\beta)\Big]^2}\Bigg(\frac{V_{max}}{n}+\frac{\zeta^2(\alpha)\norm{R}_\infty^2\norm{f}_{L^2(D)}}{2^{2\alpha-2}\pi^{2\alpha}n^{2\alpha}}\Bigg)M^{2\alpha+1}+M^{-2\theta}E^2,
		\end{align*}
		where $R_0=\inf_{t\in[0,T]}|R(t)|$ and $\norm{R}_\infty=\sup_{t\in[0,T]}|R(t)|$ and $\zeta(\cdot)$ is the Riemann zeta function.
	\end{theorem}
	\begin{remark}\label{Rmk:2.2}
		The natural numbers $n$ and $M$ are called regularization parameters. If $M^{2\alpha+1}=o(n)$, then
		\begin{equation}\label{EqOrd}
			\mathbb{E}\norm{\tilde{f}_{n,M}(x)-f(x)}^2_{L^2(D)}=O\Bigg[\max\Big(\frac{M^{2\alpha+1}}{n},M^{-2\theta}\Big)\Bigg].  
		\end{equation}
		Thus, choosing
		\begin{equation}\label{Apriori}
			M=n^{\frac{1}{1+2\alpha+2\theta}}
		\end{equation}
		in Eq. \eqref{EqOrd}, we can conclude that $\mathbb{E}\norm{\tilde{f}_{n,M}(x)-f(x)}^2_{L^2(D)}$ is of order $\Big(\frac{1}{n}\Big)^{\frac{2\theta}{1+2\alpha+2\theta}}.$ 
	\end{remark}
	\begin{remark}\label{Rmk-largeM}
		The decay of $E_{a,a}(-x)$ for large $x>0$  may cause the regularization method to become unstable when $M$ is excessively large. However, the \textit{a priori} selection rule \eqref{Apriori} ensures that $M$ remains in an admissible range.
	\end{remark}
	%\subsection{Ill-posedness of the inverse source problem}\label{ill-posed}
	
	As mentioned in the Introduction, problem \eqref{MainEq} is ill-posed. In the next Proposition, we show why this is the case. The proof of this Proposition is provided in the Appendix.
	\begin{proposition} \label{prop:illposed} 
		Let \[ K:L^2(D)\to L^2(D), \qquad Kf=u(T,\cdot), \] denote the forward operator associated with \eqref{MainEq}, where $u$ is the solution of \[ \partial_t^\beta u +(-\Delta)^{\alpha/2}u = R(t)f(x), \qquad u(0,x)=0. \] Assume that $R(t)\ge R_0>0$ on $[0,T]$. Then the following hold: 
		\begin{enumerate} 
			\item The operator $K$ is compact on $L^2(D)$. 
			\item The inverse operator $K^{-1}$ is unbounded on $\mathcal R(K)$-- the range of $K$. 
			\item Consequently, the inverse source problem of recovering $f$ from the final observation $u(T,\cdot)$ is ill-posed in the sense of Hadamard. Moreover, there exists a sequence of perturbations $\{\delta_m\}_{m\ge1}\subset L^2(D)$ such that  $\|K^{-1}\delta_m\|_{L^2(D)} \to\infty $ as $ \|\delta_m\|_{L^2(D)}\to0 $, showing instability with respect to noisy measurements. 
		\end{enumerate} 
	\end{proposition}

	Next, we provide a simple example to show that a small perturbation in the measured final data can produce an arbitrary large error in the recovered source as stated above.
	
	\begin{example}\label{ex:illposed}
		Consider the inverse source problem \eqref{MainEq} with final observation
		$
		u_T=Kf,
		$
		where $K$ denotes the forward operator defined above. Let
		$
		\delta_m(x)=m^{-\alpha/2}\phi_m(x),
		$
		where $\phi_m$ is the $m^{th}$ eigenfunction introduced in
		\eqref{EigPair}. It follows that
		$
		\|\delta_m\|_{L^2(D)}
		=
		m^{-\alpha/2}
		\longrightarrow 0 \quad \text{as}
		\quad m\to\infty.
		$
		
		Thus $\delta_m$ represents an arbitrarily small perturbation of the
		final observation. Now suppose that the measured data are
		$
		u_T^\delta=u_T+\delta_m .
		$
		Using the inversion formula \eqref{InF}, the perturbation in the
		reconstructed source is given by
		$
		e_m:=K^{-1}\delta_m
		=
		m^{-\alpha/2}A_m^{-1}\phi_m,
		$
		where
		\[
		A_m
		=
		\int_0^T
		(T-s)^{\beta-1}
		E_{\beta,\beta}
		\!\left(
		-\pi^\alpha m^\alpha (T-s)^\beta
		\right)
		R(s)\,ds \ \text{is the amplification factor}.
		\]
		
		By Lemma~\ref{lm:1},
		$
		A_m
		\le
		\frac{\|R\|_\infty}
		{\pi^\alpha m^\alpha}.
		$
		Hence
		%\[
		%A_m^{-1}
		%\ge
		%\frac{\pi^\alpha m^\alpha}
		%{\|R\|_\infty},
		%\]
		$
		\|e_m\|_{L^2(D)}
		:=
		m^{-\alpha/2}A_m^{-1}
		\ge
		\frac{\pi^\alpha}{\|R\|_\infty}
		m^{\alpha/2}.
		$
		
		Since $\alpha>0$,
		%\[
		%m^{\alpha/2}\to\infty.
		%\]
		it follows that
		$
		\|e_m\|_{L^2(D)}
		\to\infty
		$
		while
		$
		\|\delta_m\|_{L^2(D)}
		\to0
		$, as $ m\to\infty$. Therefore an arbitrarily small high-frequency perturbation in the
		measured final data can generate an arbitrarily large error in the
		recovered source. This demonstrates the instability of the
		inverse source problem.
	\end{example}

	%We can  connect it to the cutoff parameter $M$ with:
	
	\begin{remark}
		Example~\ref{ex:illposed} shows that the instability originates from
		high-frequency modes. Indeed, the amplification factor satisfies
		\[
		A_p^{-1}=O(p^\alpha),
		\qquad p\to\infty.
		\]
		The truncated estimator $\tilde f_{n,M}$ removes all frequencies with
		index $p>M$. Thus the  modes responsible for the instability
		are filtered out. More precisely, the regularized inverse operator satisfies
		\[
		K_M^{-1}\phi_p=
		\begin{cases}
			A_p^{-1}\phi_p, & p\le M,\\
			0, & p>M,
		\end{cases}
		\]
		and therefore
		\[
		\|K_M^{-1}\|
		\le
		C M^\alpha.
		\]
		The parameter $M$ controls the trade-off between stability and
		approximation accuracy: increasing $M$ reduces the truncation bias but
		increases the amplification of measurement noise.
		This phenomenon is reflected in the error estimate of
		Theorem~\ref{MainTh}.
	\end{remark}

	%This example fits naturally right before the introduction of the regularized reconstruction f~n,M\widetilde f_{n,M}f​n,M​ and clearly motivates why the spectral cutoff MMM is necessary
	
	Without further ado, we provide the proof of our main result in the next section.
	
	\section{Proof of the main result}
	The proof of the main result requires the following five intermediary results.
	\begin{lemma}\label{lm:SakaYama}\cite[Lemma 3.2]{SakaYama}
		Let $\lambda>0$ and  $\gamma>0$. Then
		$$
		\frac{d}{dt}E_\gamma(-\lambda t^\gamma)=-\lambda t^{\gamma-1}E_{\gamma,\gamma}(-\lambda t^\gamma), \quad t>0.
		$$
	\end{lemma}
	\begin{lemma}\label{lm:1} 
		Let $R:[0,T]\rightarrow\mathbb{R}^+$ be a continuous function such that $0<R_0=\inf_{t\in[0,T]} R(t)$. Let $\norm{R}_\infty=\sup_{t\in[0,T]} R(t).$ Then for all $p\in\mathbb{N}$, we have
		\begin{equation*}
			\frac{R_0[1-E_\beta(-T^\beta)]}{\pi^\alpha p^\alpha}\leq \int\limits_0^T(T-s)^{\beta-1}E_{\beta,\beta}\Big(-\pi^\alpha p^\alpha(T-s)^\beta\Big)R(s)ds\leq \frac{\norm{R}_\infty}{\pi^\alpha p^\alpha}.
		\end{equation*}
	\end{lemma}
	\begin{proof}
		Using Lemma \ref{lm:SakaYama}, we get
		\begin{align*}
			\int\limits_0^T(T-s)^{\beta-1}E_{\beta,\beta}\Big(-\pi^\alpha p^\alpha(T-s)^\beta\Big)ds=& -\frac{1}{\pi^\alpha p^\alpha}\int\limits_0^T\frac{d}{ds}E_{\beta}(-\pi^\alpha p^\alpha s^\beta) ds \\
			=&\frac{1-E_\beta(-\pi^\alpha p^\alpha T^\beta)}{\pi^\alpha p^\alpha}\leq \frac{1}{\pi^\alpha p^\alpha}.
		\end{align*}
		Therefore, 
		\begin{align*}
			\int\limits_0^T(T-s)^{\beta-1}E_{\beta,\beta}\Big(-\pi^\alpha p^\alpha(T-s)^\beta\Big)R(s)ds\leq &\Big[\sup_{t\in[0,T]}R(t)\Big]\int\limits_0^T(T-s)^{\beta-1}E_{\beta,\beta}\Big(-\pi^\alpha p^\alpha(T-s)^\beta\Big)R(s)ds\\
			&\leq \frac{\norm{R}_\infty}{\pi^\alpha p^\alpha}.
		\end{align*}
		Similarly, since $E_\gamma(-\tau T^\gamma)\leq E_\gamma(-T^\gamma)$ for $\tau\geq 1$ (see \cite{Pollard}), we have
		\begin{align*}
			\int\limits_0^T(T-s)^{\beta-1}E_{\beta,\beta}\Big(-\pi^\alpha p^\alpha(T-s)^\beta\Big)R(s)ds\geq &\Big[\inf_{t\in[0,T]}R(t)\Big]\int\limits_0^T(T-s)^{\beta-1}E_{\beta,\beta}\Big(-\pi^\alpha p^\alpha(T-s)^\beta\Big)ds\\
			&\geq R_0\frac{1-E_\beta(-\pi^\alpha p^\alpha T^\beta)}{\pi^\alpha p^\alpha}\geq R_0\frac{1-E_\beta(-T^\beta)}{\pi^\alpha p^\alpha}.
		\end{align*}
		
		This concludes the proof.
	\end{proof}
	\begin{lemma}\cite[Lemma 3.4 on p.144]{Eub}\label{ProdPhi}
		Let $p=1,2, \cdots,n-1$ and $q=1,2,\cdots, $   with $x_k=\frac{2k-1}{2n}$ and $\phi_p$ as defined in Eq. \eqref{EigPair}. Then we have
		\begin{equation*}
			\Xi_{p,q}=n^{-1}\sum\limits_{k=1}^n\phi_p(x_k)\phi_q(x_k)
			=\begin{cases}
				\ \  1,& \ \text{if} \ q-p=2\ell n \ \text{or}\ q+p=2\ell n \  \text{for} \ \ell \ \text{even}\\
				-1 ,& \ \text{if} \ q-p=2\ell n \ \text{or}\ q+p=2\ell n \ \text{for} \ \ell \ \text{odd}\\
				\ \ 0,& \ \text{otherwise}.
			\end{cases}
		\end{equation*}
		In particular, if $q=1,2,\cdots n-1$, then
		\begin{equation*}
			\Xi_{p,q}=\begin{cases}
				1,& \ \text{if} \ p=q\\
				0,& \ \text{otherwise}. 
			\end{cases}  
		\end{equation*}
		Also,
		\begin{equation}\label{SumPhi}
			n^{-1}\sum\limits_{k=1}^n\phi_p(x_k)
			=\begin{cases}
				(-1)^\ell \sqrt{2},& \ \text{if} \ p= 2\ell n\\
				0,& \ \text{if} \ p\neq 2\ell n.   
			\end{cases}  
		\end{equation}
	\end{lemma}
	\begin{lemma}\label{lm:2}
		Let $p,n\in\mathbb{N}$ such that $0\leq p\leq n-1.$ Assume that $u_T$ is piecewise $C^1$ on $[0,1].$ Then
		\begin{equation*}
			\Big\langle u_T(x_k),\phi_p(x_k)\Big\rangle =
			\begin{cases}
				& n^{-1}\sum\limits_{k=1}^n u_T(x_k)-\tilde{G}_{n0}, \ \ \ \qquad\qquad \text{if} \ p=0,\\
				& n^{-1}\sum\limits_{k=1}^n u_T(x_k)\phi_p(x_k)-\tilde{G}_{np}, \ \qquad \text{if} \ 1\leq p\leq n-1,\\
			\end{cases}
		\end{equation*}
		where
		\begin{equation}\label{G-Tild}
			\tilde{G}_{np}=\begin{cases}
				&\sqrt{2}\sum\limits_{\ell=1}^\infty (-1)^\ell \Big\langle u_T(x_k),\phi_{2\ell n}(x_k)\Big\rangle , \ \qquad\qquad\qquad\qquad\qquad \qquad\quad\text{if} \ p=0\\
				&\sum\limits_{\ell=1}^\infty (-1)^\ell\Bigg[ \Big\langle u_T(x_k),\phi_{p+2\ell n}(x_k)+\Big\langle u_T(x_k),\phi_{-p+2\ell n}(x_k)\Big\rangle\Bigg] , \ \qquad\text{if} \ 1\leq p\leq n-1.\\ 
			\end{cases}  
		\end{equation}
	\end{lemma}
	\begin{proof}
		Since the eigenfunctions $\{\phi_p\}_{q\geq 0}$ form a complete orthonormal basis of $L^2(D)$, we can write $u_T$ as follows:
		\begin{equation*}
			u_T(x_k)=\langle u_T(x),\phi_0(x)\rangle+\sum\limits_{q=1}^\infty \langle u_T(x),\phi_q(x)\rangle \phi_q(x_k).
		\end{equation*}
		It follows that 
		\begin{align}\label{lm:Part1}
			\begin{split}
				\sum\limits_{k=1}^n u_T(x_k)=&n\Big\langle u_T(x),\phi_0(x)\Big\rangle+\sum\limits_{q=1}^\infty\Big\langle u_T(x),\phi_q(x)\Big\rangle\sum\limits_{k=1}^n\phi_q(x_k)\\
				=&n\Bigg[\Big\langle u_T(x),\phi_0(x)\Big\rangle+\tilde{G}_{n0}\Bigg].
			\end{split}
		\end{align}
		Note the use of Eq. \eqref{SumPhi} in the last line. Thus for $p\geq 1$, it follows that
		\begin{align*}
			\begin{split}
				n^{-1}\sum\limits_{k=1}^n u_T(x_k)\phi_p(x_k)=&n^{-1}\Bigg[\sum\limits_{q=1}^n \langle u_T(x),\phi_q(x)\rangle \Big[ \sum\limits_{k=1}^n \phi_q(x_k)\phi_p(x_k)\Big]+\sum\limits_{q=n+1}^\infty \langle u_T(x),\phi_q(x)\rangle \Big[ \sum\limits_{k=1}^n \phi_q(x_k)\phi_p(x_k)\Big]\Bigg].
			\end{split}
		\end{align*}
		
		Using Lemma \ref{ProdPhi}, we get, for $1\leq q\leq n,$
		
		\begin{equation}\label{Eq:1}
			\langle u_T(x),\phi_q(x)\rangle \Big[ \sum\limits_{k=1}^n \phi_q(x_k)\phi_p(x_k)\Big]
			=\begin{cases}
				&n\langle u_T(x),\phi_q(x)\rangle , \qquad \text{if}\  p=q\\
				&0,  \ \qquad\qquad\qquad\qquad \text{if}\  p\neq q, 
			\end{cases}
		\end{equation}

		and for $q>n,$

		\begin{equation}\label{TailSum}
			\langle u_T(x),\phi_q(x)\rangle \Big[ \sum\limits_{k=1}^n \phi_q(x_k)\phi_p(x_k)\Big]
			=\begin{cases}
				&(-1)^\ell n\langle u_T(x),\phi_q(x)\rangle , \ \quad \text{if}\  q-p=2\ell n \ \text{or}\  q+p=2\ell\\
				&0,  \qquad \qquad\qquad\qquad\qquad \text{otherwise}.
			\end{cases}
		\end{equation}
		Eq. \eqref{TailSum} implies that
		\begin{equation}\label{Eq:2}
			n^{-1}\sum\limits_{q=n+1}^\infty \langle u_T(x),\phi_q(x)\rangle \Big[ \sum\limits_{k=1}^n \phi_q(x_k)\phi_p(x_k)\Big] 
			=\sum\limits_{\ell=1}^\infty (-1)^\ell\Bigg[\Big\langle u_T(x_k),\phi_{p+2\ell n}(x_k)+\Big\langle u_T(x_k),\phi_{-p+2\ell n}(x_k)\Big\rangle\Bigg].
		\end{equation}
		Next, combining Eq. \eqref{Eq:1} \eqref{TailSum} and \eqref{Eq:2} leads to 
		\begin{equation}\label{lm:Part2}
			n^{-1}\sum\limits_{k=1}^n u_T(x_k)\phi_p(x_k)=\langle u_T(x),\phi_p(x)\rangle +\tilde{G}_{np}.
		\end{equation}
		Finally, combining Eq. \eqref{lm:Part1} and \eqref{lm:Part2} concludes the proof.
	\end{proof}
	\begin{lemma}
		Let $M\in\mathbb{N}$ be such that $0<M<n$. Assume that $u_T$ is defined as in Lemma \ref{lm:2}. Then the source function is given by
		\begin{equation}\label{fExpan}
			\begin{split}
				f(x)=&\frac{\frac{1}{n}\sum\limits_{k=1}^n u_T(x_k)-\tilde{G}_{n0}}{\int\limits_0^T(T-s)^{\beta-1}R(s)ds}+\sum\limits_{p=1}^M\frac{\frac{1}{n}\sum\limits_{k=1}^n u_T(x_k)\phi_p(x_k)-\tilde{G}_{np}}{\int\limits_0^T(T-s)^{\beta-1}E_{\beta,\beta}\big(-\pi^\alpha p^\alpha(T-s)^\beta\big)R(s)ds} \phi_p(x)\\
				&\qquad+  \sum\limits_{p=M+1}^\infty\frac{\big\langle u_T(x),\phi_p(x)\big\rangle }{\int\limits_0^T(T-s)^{\beta-1}E_{\beta,\beta}\Big(-\pi^\alpha p^\alpha(T-s)^\beta\Big)R(s)ds}\phi_p(x).
			\end{split}
		\end{equation} 
	\end{lemma}
	\begin{proof}
		By virtue of \cite[Theorem 2.4]{SakaYama}, the solution of \eqref{MainEq} satisfies 
		\begin{equation}\label{Eq:3}
			\Big\langle u(t,x), \phi_p(x)\Big\rangle=\int\limits_0^t (t-s)^{\beta-1}E_{\beta, \beta}\Big(-\pi^\alpha p^\alpha(t-s)^\beta\Big)R(s)\Big\langle f(x), \phi_p(x)\Big\rangle ds,
		\end{equation}
		where we have used the fact that $u(0,x)=0$ and $F(t,x)=R(t)f(x).$ Letting $t=T$ in Eq. \eqref{Eq:3} yields
		\begin{equation}\label{InF}
			\Big\langle f(x), \phi_p(x)\Big\rangle=\frac{ \Big\langle u(T,x), \phi_p(x)\Big\rangle}{\int\limits_0^T (T-s)^{\beta-1}E_{\beta, \beta}\Big(-\pi^\alpha p^\alpha(T-s)^\beta\Big)R(s)ds} \ \text{for} \ p=0,1,2\cdots, 
		\end{equation}
		This implies that the function $f$ has the following expansion
		\begin{equation}\label{f:expan2}
			f(x)=\frac{ \Big\langle u(T,x), \phi_0(x)\Big\rangle}{\int\limits_0^T (T-s)^{\beta-1}R(s)ds} +\sum\limits_{p=1}^\infty\frac{ \Big\langle u(T,x), \phi_p(x)\Big\rangle}{\int\limits_0^T (T-s)^{\beta-1}E_{\beta, \beta}\Big(-\pi^\alpha p^\alpha(T-s)^\beta\Big)R(s)ds} \phi_p(x). 
		\end{equation}
		%Using Lemma \ref{lm:2}, we have
		% \begin{equation}\label{fExpan:1}
			%\frac{ \Big\langle u(T,x), \phi_0(x)\Big\rangle}{\int\limits_0^T (T-s)^{\beta-1}R(s)ds}=  \frac{ n^{-1}\sum\limits_{k=1}^n u_T(x_k)-G_{n0}}{\int\limits_0^T (T-s)^{\beta-1}R(s)ds}. 
			%\end{equation}
			Using Lemma \ref{lm:2}, the second term in \eqref{f:expan2} can be further expanded as
			\begin{equation}\label{fExpan:2}
				\begin{split}
					&\sum\limits_{p=1}^\infty\frac{ \Big\langle u(T,x), \phi_p(x)\Big\rangle}{\int\limits_0^T (T-s)^{\beta-1}E_{\beta, \beta}\Big(-\pi^\alpha p^\alpha(T-s)^\beta\Big)R(s)ds} \phi_p(x)\\
					&\qquad\qquad\qquad\qquad=  \sum\limits_{p=1}^M\frac{ n^{-1}\sum\limits_{k=1}^n u_T(x_k)\phi_p(x_k)-\tilde{G}_{np}}{\int\limits_0^T (T-s)^{\beta-1}E_{\beta, \beta}\Big(-\pi^\alpha p^\alpha(T-s)^\beta\Big)R(s)ds} \phi_p(x)\\
					&\qquad\qquad\qquad\qquad\qquad\qquad+ \sum\limits_{p=M+1}^\infty\frac{ \Big\langle u(T,x), \phi_p(x)\Big\rangle}{\int\limits_0^T (T-s)^{\beta-1}E_{\beta, \beta}\Big(-\pi^\alpha p^\alpha(T-s)^\beta\Big)R(s)ds} \phi_p(x).  
				\end{split}
			\end{equation}
			Thus, substituting \eqref{fExpan:2}  into \eqref{f:expan2} and then applying Lemma \ref{lm:2} concludes the proof.
		\end{proof}
		We are now ready to prove our main result.
		\subsection{Proof of Main Results}

		\begin{proof}[Proof of Theorem \ref{MainTh}]
			Using Eq. \eqref{Eq:3} combined with Lemma \ref{lm:1}, we have the following estimate
			
			\begin{equation}\label{InProd}
				\begin{split}
					\Big|\Big\langle u(t,x), \phi_p(x)\Big\rangle\Big| =&\int\limits_0^t (t-s)^{\beta-1}E_{\beta, \beta}\Big(-\pi^\alpha p^\alpha(t-s)^\beta\Big)ds\Big|\Big\langle f(x), \phi_p(x)\Big\rangle \Big|\\
					\leq & \frac{\norm{R}_\infty\norm{f}_{L^2(D)}}{\pi^\alpha p^\alpha}.
				\end{split}
			\end{equation}
			Next, using \eqref{ftExpan} and \eqref{fExpan}, we get
			\begin{equation*}
				\begin{split}
					\tilde{f}_{n,M}(x)-f(x)=&\frac{\frac{1}{n}\sum\limits_{k=1}^n \epsilon_k+\tilde{G}_{n0}}{\int\limits_0^T(T-s)^{\beta-1}R(s)ds}+\sum\limits_{p=1}^M\frac{\frac{1}{n}\sum\limits_{k=1}^n \epsilon_k\phi_p(x_k)+\tilde{G}_{np}}{\int\limits_0^T(T-s)^{\beta-1}E_{\beta,\beta}\big(-\pi^\alpha p^\alpha(T-s)^\beta\big)R(s)ds} \phi_p(x)\\
					&\qquad-  \sum\limits_{p=M+1}^\infty\frac{\big\langle u_T(x),\phi_p(x)\big\rangle }{\int\limits_0^T(T-s)^{\beta-1}E_{\beta,\beta}\Big(-\pi^\alpha p^\alpha(T-s)^\beta\Big)R(s)ds}\phi_p(x).
				\end{split}
			\end{equation*}
			Now, we use Parseval's identity  and the properties of the noises $\epsilon_k$ to obtain
			\begin{equation*}
				\begin{split}
					\mathbb{E}\norm{\tilde{f}_{n,M}(x)-f(x)}^2_{L^2(D)}=&\underbrace{\frac{\frac{1}{n^2}\sum\limits_{k=1}^n \sigma_k^2+\tilde{G}_{n0}^2}{\Big[\int\limits_0^T(T-s)^{\beta-1}R(s)ds\Big]^2}}_{:=I_1}+\underbrace{\sum\limits_{p=1}^M\frac{\frac{1}{n^2}\sum\limits_{k=1}^n \sigma^2_k+\tilde{G}^2_{np}}{\Big[\int\limits_0^T(T-s)^{\beta-1}E_{\beta,\beta}\big(-\pi^\alpha p^\alpha(T-s)^\beta\big)R(s)ds\Big]^2}}_{:=I_2}\\
					&\qquad+  \underbrace{\sum\limits_{p=M+1}^\infty\Bigg[\frac{\big\langle u_T(x),\phi_p(x)\big\rangle }{\int\limits_0^T(T-s)^{\beta-1}E_{\beta,\beta}\big(-\pi^\alpha p^\alpha(T-s)^\beta\big)R(s)ds}\Bigg]^2}_{:=I_3}.
				\end{split}
			\end{equation*}
			We now find upper bounds for the terms $I_1,I_2$ and $I_3.$
			Combining Eq. \eqref{G-Tild} and \eqref{InProd} yields
			\begin{equation}\label{G:n0}
				\begin{split}
					\tilde{G}_{n0}\leq& \sqrt{2}\sum\limits_{\ell=1}^\infty\frac{\norm{R}_{\infty}\norm{f}_{L^2(D)}}{2^{\alpha}\pi^\alpha n^\alpha \ell^\alpha }\\
					\leq & \frac{\zeta(\alpha)\norm{R}_{\infty}\norm{f}_{L^2(D)}}{2^{\alpha-\frac{1}{2}}\pi^\alpha n^\alpha},
				\end{split}  
			\end{equation}
			where $\zeta(\cdot)$ is the Riemann-zeta function.
			
			Similarly, 
			
			\begin{equation}\label{G:np}
				\begin{split}
					\tilde{G}_{np}\leq& 
					\frac{\norm{R}_{\infty}\norm{f}_{L^2(D)}}{\pi^\alpha }\sum\limits_{\ell=1}^\infty \Bigg[\frac{1}{(p+2\ell n)^\alpha}+\frac{1}{(-p+2\ell n)^\alpha}\Bigg] \\
					\leq & \frac{\zeta(\alpha)\norm{R}_{\infty}\norm{f}_{L^2(D)}}{2^{\alpha-1}\pi^\alpha n^\alpha}.
				\end{split}  
			\end{equation}
			Since $\sigma^2_k<V_{max},$ using \eqref{G:n0}, we estimate $I_1$ as
			
			\begin{equation}\label{I1}
				I_1\leq \frac{\beta^2}{R_0^2T^{2\beta}}\Bigg[\frac{V_{max}}{n}+\frac{\zeta^2(\alpha)\norm{R}^2_{\infty}\norm{f}^2_{L^2(D)}}{2^{2\alpha-1}\pi^{2\alpha} n^{2\alpha}}\Bigg].
			\end{equation}
			Next, using \eqref{G:np}, we get
			\begin{equation}
				I_2\leq \Bigg[\frac{V_{max}}{n}+\frac{\zeta^2(\alpha)\norm{R}^2_{\infty}\norm{f}^2_{L^2(D)}}{2^{2\alpha-2}\pi^{2\alpha} n^{2\alpha}}\Bigg]\sum\limits_{p=1}^M\Bigg(\int\limits_0^T(T-s)^{\beta-1}E_{\beta,\beta}\big(-\pi^\alpha p^\alpha(T-s)^\beta\big)R(s)ds\Bigg)^{-2}.
			\end{equation}
			Further involving Lemma \ref{lm:1} yields,
			\begin{equation}\label{I2}
				\begin{split}
					I_2\leq& \Bigg[\frac{V_{max}}{n}+\frac{\zeta^2(\alpha)\norm{R}^2_{\infty}\norm{f}^2_{L^2(D)}}{2^{2\alpha-2}\pi^{2\alpha} n^{2\alpha}}\Bigg]\sum\limits_{p=1}^M\frac{\pi^{2\alpha}p^{2\alpha}}{R_0^2\big[1-E_\beta(-T^\beta)\big]^2}\\
					\leq & \frac{\pi^{2\alpha}}{R_0^2\big[1-E_\beta(-T^\beta)\big]^2}\Bigg[\frac{V_{max}}{n}+\frac{\zeta^2(\alpha)\norm{R}^2_{\infty}\norm{f}^2_{L^2(D)}}{2^{2\alpha-2}\pi^{2\alpha} n^{2\alpha}}\Bigg]M^{2\alpha+1}.   
				\end{split}
			\end{equation}
			Using \eqref{InF}, we can rewrite $I_3$ as
			$$
			I_3=\sum\limits_{p=M+1}^\infty\Big|\big\langle f(x),\phi_p(x)\big\rangle \Big|^2.
			$$
			It follows that
			\begin{equation}\label{I3}
				I_3\leq M^{-2\theta}\sum\limits_{p=M+1}^\infty p^{2\theta} \Big|\big\langle f(x),\phi_p(x)\big\rangle \Big|^2\leq M^{-2\theta}\norm{f}^2_{H^\theta(D)}.
			\end{equation}
			Note that we have use the fact that $p^{-2\theta}< M^{-2\theta}$ for $p>M$ in the first inequality in \eqref{I3}. Finally, combining the estimates \eqref{I1}, \eqref{I2}, and \eqref{I3}, we conclude the proof.
		\end{proof}
		
		We now proceed to verify our main results using some numerical examples.
		%\newpage
		\section{Numerical Approximation}
		In this section, we discuss the numerical approximation of the spatial component $f(x)$ of the source function  from observations of the final data $\tilde{u}_T$,  of $u(T,x)$ for $0 < x < 1$, where $u(t,x)$ solves Eq. \eqref{MainEq}. We focus here on the trigonometric method in nonparametric regression associated with the truncated expansion method. In our numerical experiment to reconstruct the source term $f_{n,M}$, %we specify a couple of reference parameters $\mathcal{P}_1^* = (\alpha_1^*, \beta_1^*)=(0.95,0.75)$ and $\mathcal{P}_2^* = (\alpha_2^*, \beta_2^*)=(1.4,0.95)$ and compute the associated regularized function $\tilde{f}_{n,M}$ for $x\in D=(0,1)$.
		we fix the temporal source factor $R(t)\equiv1$ and $T=1$, for simplicity. These choices allow us to analytically compute the Fourier modes used in the truncation formula \eqref{ftExpan}.  The forward solution is constructed using the orthonormal Neumann eigenfunctions \(\phi_0(x)=1\) and \(\phi_p(x)=\sqrt2\cos(p\pi x)\), \(p\ge1\). The Fourier coefficients of the source are calculated analytically, and the final-time solution is approximated by a truncated spectral expansion containing the first 300 nonconstant modes. The corresponding fractional diffusion coefficients are evaluated using the Mittag-Leffler function.
		A stable numerical evaluation of the Mittag-Leffler function $E_{\beta,1}(-x)$ was carried out using a combination of a power-series expansion for small arguments and Pollard’s integral representation for large arguments. For each sample size \(n\), the exact final-time solution is evaluated at the midpoint observation locations \(x_k=(2k-1)/(2n)\), \(k=1,\ldots,n\). Independent Gaussian noise with mean zero and variance \(\sigma^2\) is then added to generate the noisy observations. The spatial source is reconstructed from these observations using the truncated spectral estimator in equation \eqref{ftExpan}.
		Finally, we fix the sample size at $n=5000$ throughout the experiments. 
		%To investigate the performance of the regularized estimator \eqref{fExpan}, we generated final-time data from the forward problem and perturbed them with independent Gaussian noise of standard deviation $\sigma=10^{-2}$ unless specified otherwise. We discuss two examples, considering two source functions with different regularities.
		
		\begin{example}
			We first consider a very smooth source function, namely the function $f(x)=\sin(4\pi x)\in C^\infty(D).$ This function is sufficiently smooth to ensure a uniform second order spatial approximation. In this case, we choose the tuning parameter $M=12$ and set $\theta=2$ and the noise level at $\sigma=1\%$. As shown in Figure \ref{fig:Ex1_Reconst} below, the reconstructed source captured the principal oscillatory behavior of $f(x)$. The numerical results are very satisfactory for different values of $\alpha$ and $\beta$.  Thus, in the following numerical tests, we only consider the cases $\alpha=1.4$ and $\beta=0.95.$  
			
			\begin{figure}[H]
				\centering
				\subfloat[ $\alpha=1.2, \ \beta=0.5$]{\includegraphics[scale=0.27]{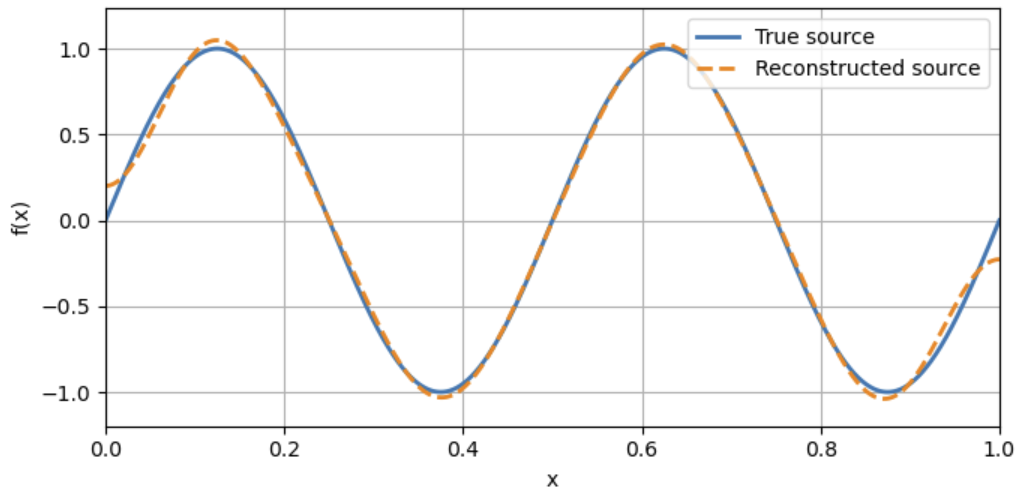}} \ \
				\subfloat[ $\alpha=1.5, \ \beta=0.75$]{\includegraphics[scale=0.27]{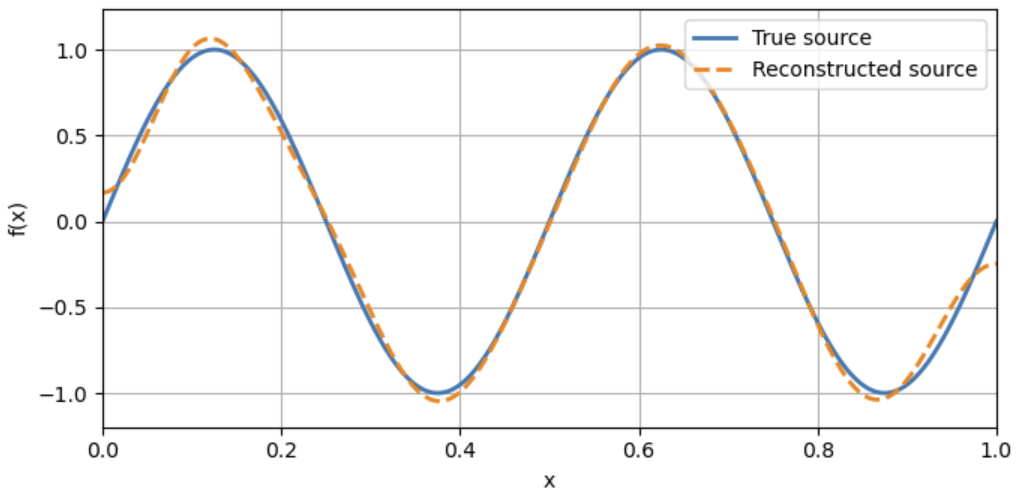}} \ \
				\subfloat[$\alpha=1.8,~ \beta=0.95$]{\includegraphics[scale=0.27]{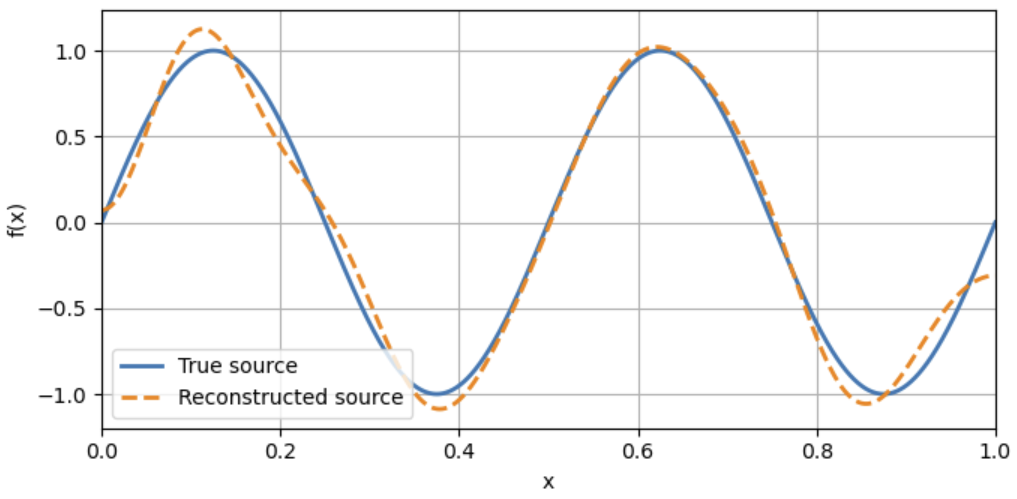}} 
				\caption{Effect of parameters  $\alpha, \beta$  
				}
				\label{fig:Ex1_Reconst}
			\end{figure}

			\vspace{0.25cm}

			Next, we provide a comparison of the numerical effectiveness of our method using different noise levels and different truncation parameter levels which are shown in Fig. \ref{fig:Ex12_Reconst}. The results clearly demonstrate that the proposed approach
			remains both robust and accurate even when the observation data are corrupted by noise
			up to 3\%.
			%But there is a defect in a priori regularization parameter choice, i.e., the a priori choice rule depends on the a priori bound of the unknown solution. Remark 4.3 is a useful a priori parameter choice rule, but it doesn’t always work well in numerical computational. Hence in the following three examples,we only choose the regularization parameter by the a posteriori rule.
			
			%\begin{figure}[H]
			%\centering
			%\includegraphics[scale=0.3]{Pics/Ex1_Pic3.png} 
			%\caption{Effect of noise level for $\alpha=1.4$ and $\beta=0.95$
				%}
			%\label{fig:Ex13_Reconst}
			%\end{figure}

			%\vspace{0.25cm}
			
			%\begin{figure}[H]
			%\centering
			%\includegraphics[scale=0.3]{Pics/Ex1_Pic4.png} 
			%\caption{Effect of truncation level for $\alpha=1.4$ and $\beta=0.95$
				%}
			%\label{fig:Ex14_Reconst}
			%\end{figure}

			\begin{figure}[H]
				\centering
				\subfloat[Effect of noise level $\sigma$ for fixed $M=12$]{\includegraphics[scale=0.3]{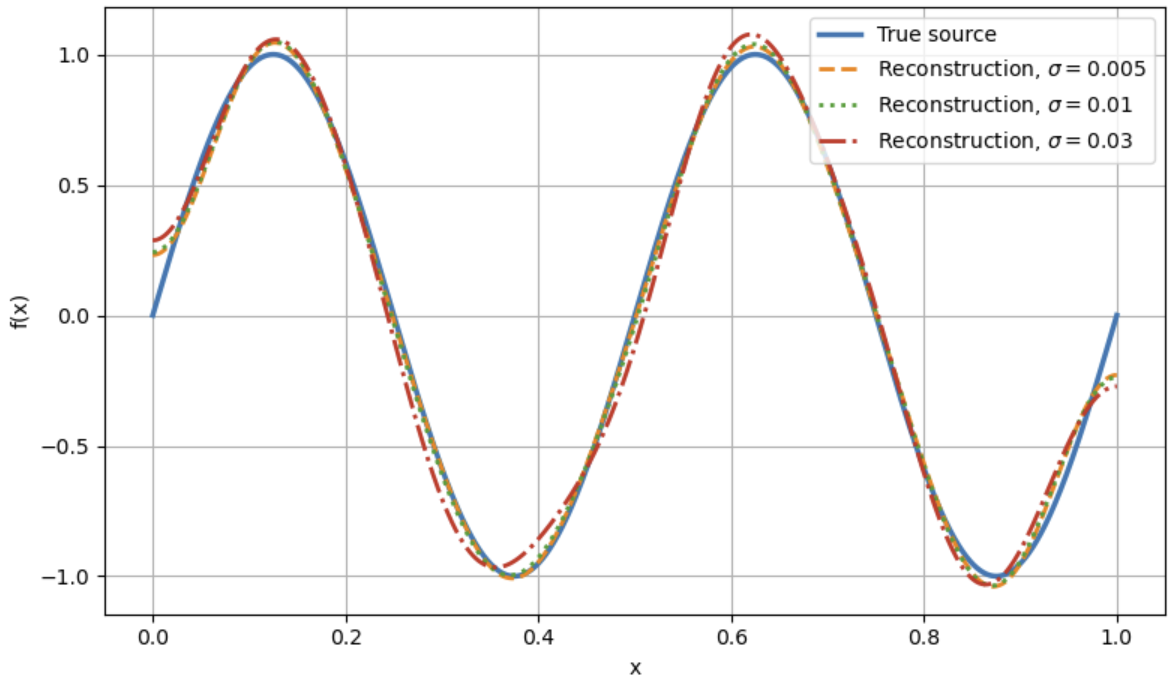}} \ \
				\subfloat[Effect of truncation level $M$ for $\sigma=0.01$]{\includegraphics[scale=0.3]{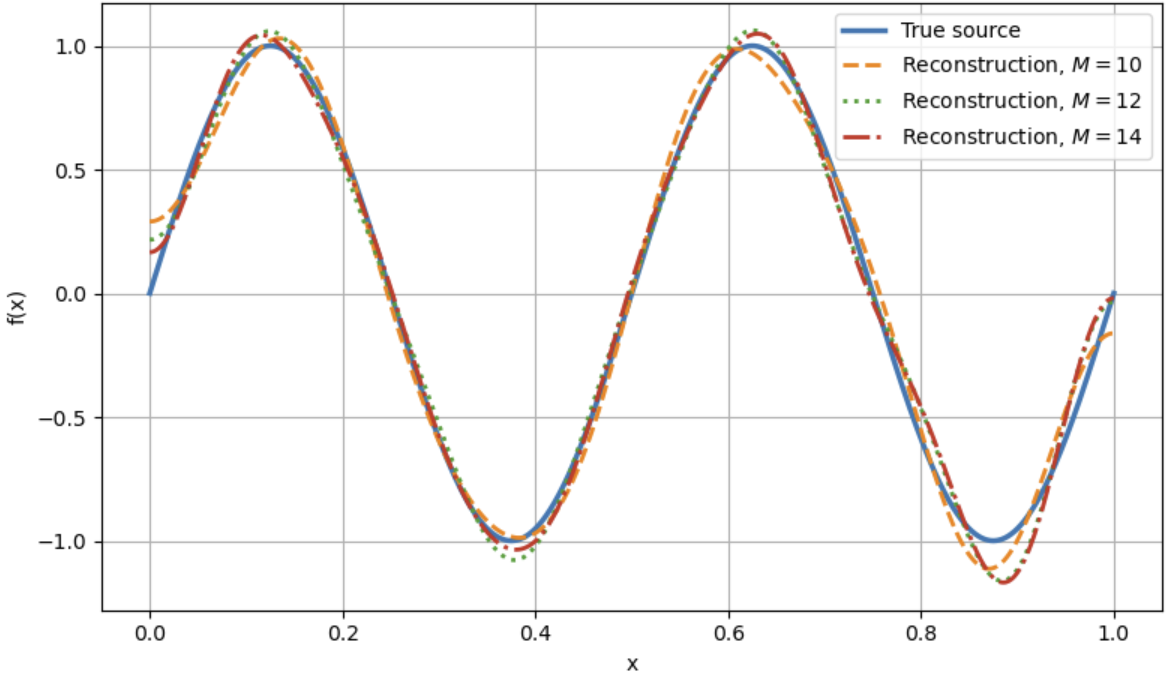}} 
				\caption{Effects of noise and truncation parameter levels }
				\label{fig:Ex12_Reconst}
			\end{figure}

			Finally, to show the accuracy of the numerical solution, the approximate $L^2$ error and relative $L^2$ error are also presented in Table \ref{tab:sin_reconstruction_errors}. The errors are relatively small; this shows the numerical accuracy of the solution.
			
			%\begin{table}[H]
			%\centering
			%\begin{tabular}{|l|cccc|}
			%\hline
			%Comparison & $\sigma$ & $M$ & $L^2$ error & Relative $L^2$ error \\
			%\hline
			%Noise level & 0.005 & 12 & 3.8969e-02 & 5.5111e-02 \\
			%Noise level & 0.010 & 12 & 4.2724e-02 & 6.0421e-02 \\
			%Noise level & 0.030 & 12 & 7.1396e-02 & 1.0097e-01 \\ \hline
			%Truncation level & 0.010 & 10 & 6.3442e-02 & 8.9720e-02 \\
			%Truncation level & 0.010 & 12 & 6.7558e-02 & 9.5541e-02 \\
			%Truncation level & 0.010 & 14 & 6.4616e-02 & 9.1380e-02 \\
			%\hline
			%\end{tabular}
			%\caption{Reconstruction errors for $f(x)=\sin(4\pi x)$ under different noise levels and spectral truncation parameters.}
			%\label{tab:sin_reconstruction_errors}
			%\end{table}

			\begin{table}[H]
				\centering
				\begin{tabular}{|l|cccc|}
					\hline
					Comparison & $\sigma$ & $M$ & $L^2$ error & Relative $L^2$ error \\
					\hline
					Noise level & 0.005 & 12 & 0.038969 & 0.055110 \\
					Noise level & 0.010 & 12 & 0.042722 & 0.060419 \\
					Noise level & 0.030 & 12 & 0.071385 & 0.10095 \\ \hline
					Truncation level & 0.010 & 10 & 0.063438 & 0.089715 \\
					Truncation level & 0.010 & 12 & 0.067552 & 0.09.5533 \\
					Truncation level & 0.010 & 14 & 0.064609 & 0.09.1371 \\
					\hline
				\end{tabular}
				\caption{Reconstruction errors for $f(x)=\sin(4\pi x)$ under different noise levels and spectral truncation parameters.}
				\label{tab:sin_reconstruction_errors}
			\end{table}
			
			Overall satisfactory effects are achieved for these different parameters in this example.
		\end{example}

		\begin{example}
			We now consider a less smooth function. Namely, we set $f(x)=|x-1/3|\in H^1(D).$ The source was reconstructed using the truncated spectral estimator, with the regularization parameter $M=4$  and $\theta=1$. Figure \ref{fig:Ex2_Reconst} displays the  results for different values of $\alpha$ and $\beta$ with a noise level of $\sigma=1\%$. The reconstructed source closely reproduced the shape of the exact source, except near the endpoints $x=0$, $x=1$ and the vicinity of the nonsmooth corner $x=1/3$,
			where some loss of accuracy is observed due to the underlying cusp in the source term. Because the results are satisfactory for these different parameters, we set $\alpha=1.5$ and $\beta=0.75$  for the following tests.

			\begin{figure}[H]
				\centering
				\subfloat[ $\alpha=1.2, \ \beta=0.5, \ \theta=1$]{\includegraphics[scale=0.27]{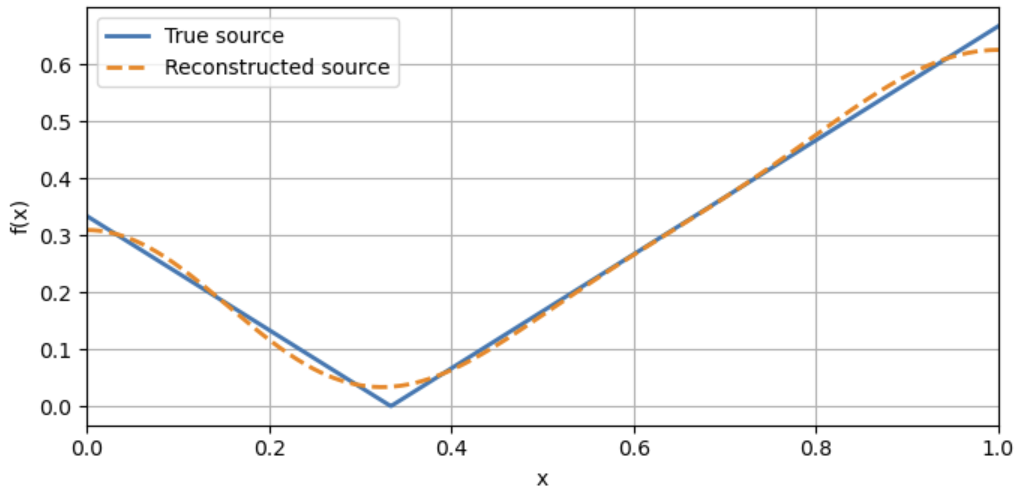}} \ \
				\subfloat[ $\alpha=1.5, \ \beta=0.75, \ \theta=1$]{\includegraphics[scale=0.27]{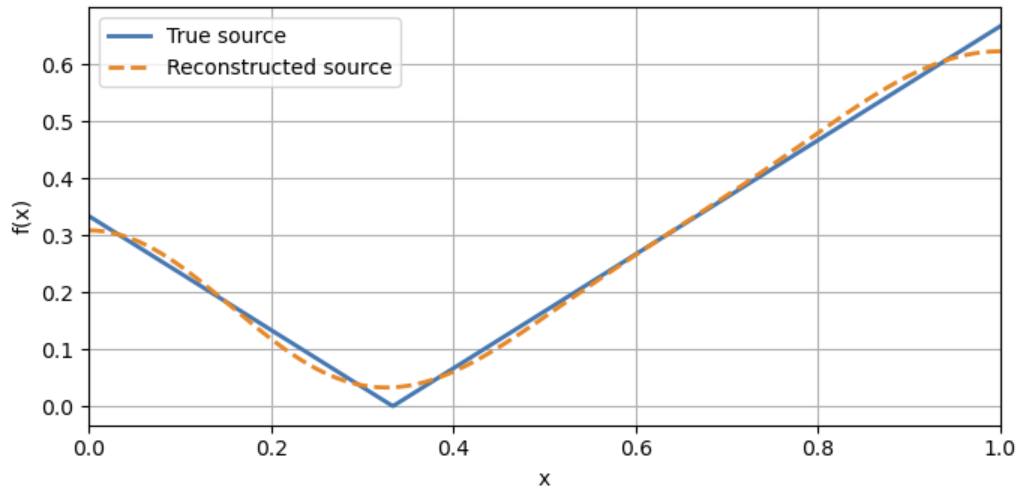}} \ \
				\subfloat[$\alpha=1.8,~ \beta=0.95, ~\theta=1$]{\includegraphics[scale=0.27]{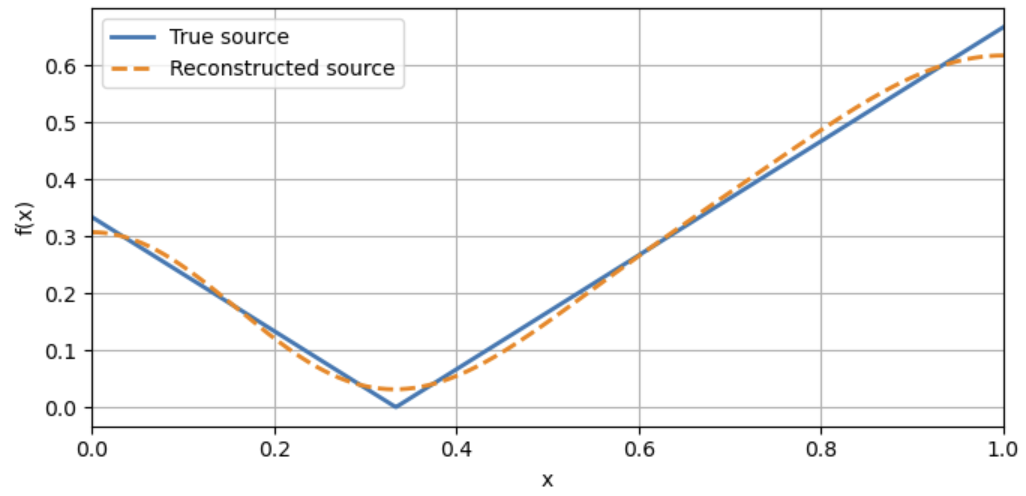}} 
				\caption{Effects of parameters of  $\alpha$ and $\beta$ 
				}
				\label{fig:Ex2_Reconst}
			\end{figure}
			
			%\vspace{0.25cm}
			
			%\begin{figure}[H]
			%\centering
			%\includegraphics[scale=0.5]{Pics/Ex2_Pic2a.png} 
			%\caption{Effect of large truncation parameter $M$
				%}
			%\label{fig:Ex2a_Reconst}
			%\end{figure}

			%\vspace{0.25cm}
			
			%\begin{figure}[H]
			%\centering
			%\includegraphics[scale=0.4]{Pics/Ex2_Pic3.png} 
			%\caption{Effect of noise level for $\alpha=1.4$ and $\beta=0.95$
				%}
			%\label{fig:Ex23_Reconst}
			%\end{figure}

			%\vspace{0.25cm}
			
			%\begin{figure}[H]
			%\centering
			%\includegraphics[scale=0.4]{Pics/Ex2_Pic4.png} 
			%\caption{Effect of truncation level for $\alpha=1.4$ and $\beta=0.95$
				%}
			%\label{fig:Ex24_Reconst}
			%\end{figure}
			
			Next, Figure  \ref{fig:Ex22_Reconst} displays the reconstruction results for different noise levels and different truncation parameter levels. Again, the  results 
			remains both robust and accurate except at the endpoints of the interval and at the location of the cusp, and so even when the observation data are corrupted by noise up to 3\%.

			\begin{figure}[H]
				\centering
				\subfloat[Effect of noise level $\sigma$ for fixed $M=4$]{\includegraphics[scale=0.35]{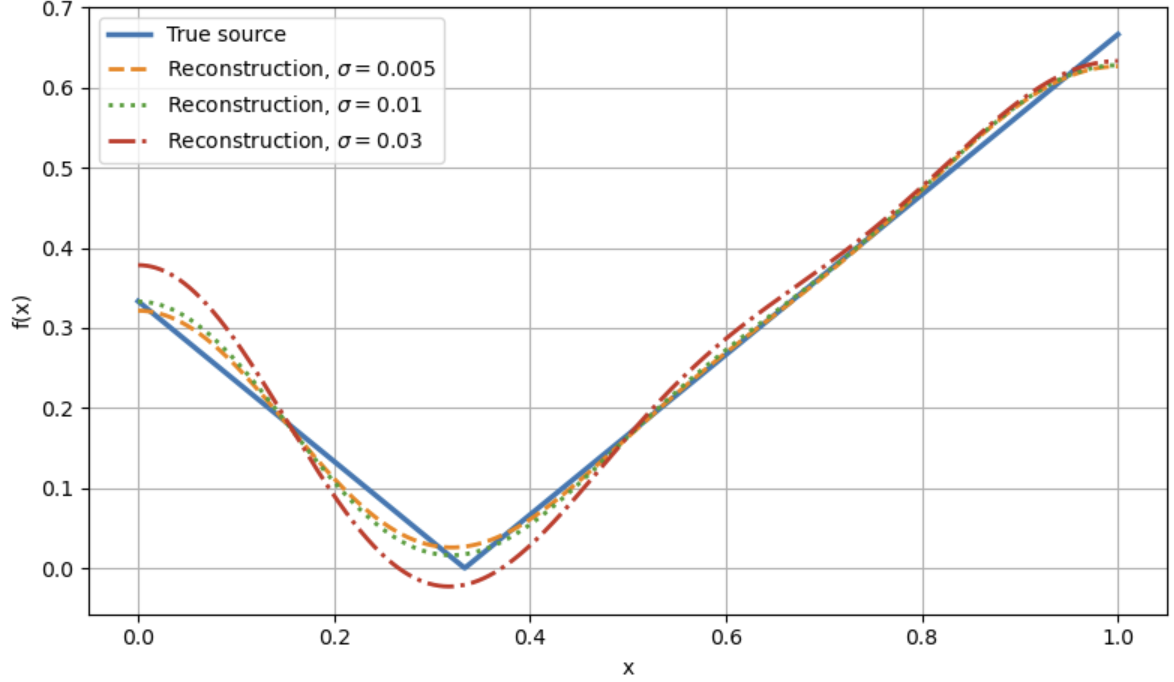}} \ \
				\subfloat[Effect of truncation level $M$ for $\sigma=0.01$]{\includegraphics[scale=0.35]{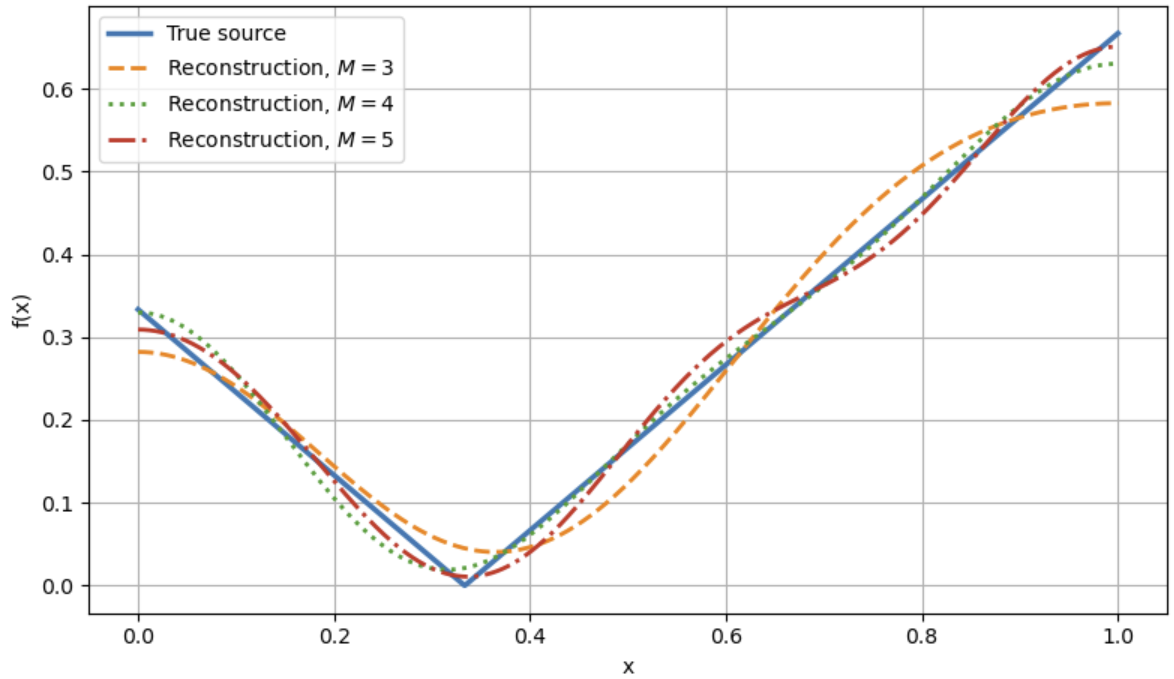}} 
				\caption{Effects of noise and truncation paramater levels}
				\label{fig:Ex22_Reconst}
			\end{figure}
			
		Finally, Table \ref{tab:absolute_reconstruction_errors} displays the approximate $L^2$ error and relative $L^2$ error. Again, the errors are relatively small, showing the numerical accuracy of the solution.
			
			%\begin{table}[H]
			%\centering
			
			%\begin{tabular}{|l|cccc|}
			%\hline
			%Comparison & $\sigma$ & $M$ & $L^2$ error & Relative $L^2$ error \\
			%\hline
			%Noise level & 0.005 & 5 & 1.0924e-02 & 3.2773e-02 \\
			%Noise level & 0.010 & 5 & 1.3225e-02 & 3.9676e-02 \\
			%Noise level & 0.030 & 5 & 2.7705e-02 & 8.3116e-02  \\ \hline
			%Truncation level & 0.010 & 3 & 2.9694e-02 & 8.9081e-02 \\
			%Truncation level & 0.010 & 4 & 1.3691e-02 & 4.1073e-02 \\
			%Truncation level & 0.010 & 5 & 1.4129e-02 & 4.2386e-02 \\
			%\hline
			%\end{tabular}
			%\caption{Reconstruction errors for $f(x)=|x-1/3|$ under different noise levels and spectral truncation parameters.}
			%\label{tab:absolute_reconstruction_errors}
			%\end{table}

			\begin{table}[H]
				\centering
				\begin{tabular}{|l|cccc|}
					\hline
					Comparison & $\sigma$ & $M$ & $L^2$ error & Relative $L^2$ error \\
					\hline
					Noise level & 0.005 & 4 & 0.012711 & 0.038132 \\
					Noise level & 0.010 & 4 & 0.015660 & 0.046980 \\
					Noise level & 0.030 & 4 & 0.03.3731 & 0.10119 \\ \hline
					Truncation level & 0.010 & 3 & 0.029947 & 0.089840 \\
					Truncation level & 0.010 & 4 & 0.014869 & 0.044607 \\
					Truncation level & 0.010 & 5 & 0.01.6335 & 0.049005 \\
					\hline
				\end{tabular}
				\caption{Reconstruction errors for $f(x)=|x-1/3|$ under different noise levels and spectral truncation parameters.}
				\label{tab:absolute_reconstruction_errors}
			\end{table}

		\end{example}
		We conclude this section by providing instances when the reconstruction \eqref{ftExpan} does not work well. More precisely, for each the two function considered in the two examples in this section, we consider values of the tuning parameters $M$ and $n$ that do not satisfy the estimates in Remark \ref{Rmk:2.2}.
		
		For the source function $f(x)=\sin(4\pi x), $ we choose the parameters $\alpha=1.4, \beta=0.95, \theta=2, M=50$ and $n=5000.$ Since the relation $M^{2\alpha+1}=o(n)$ is not satisfied, the expected error in the reconstruction is high and in this case, the reconstruction does not closely reproduce the shape of the source as shown in Figure \ref{fig:Ex1a_Reconst} below.
		\begin{figure}[H]
			\centering
			\includegraphics[scale=0.5]{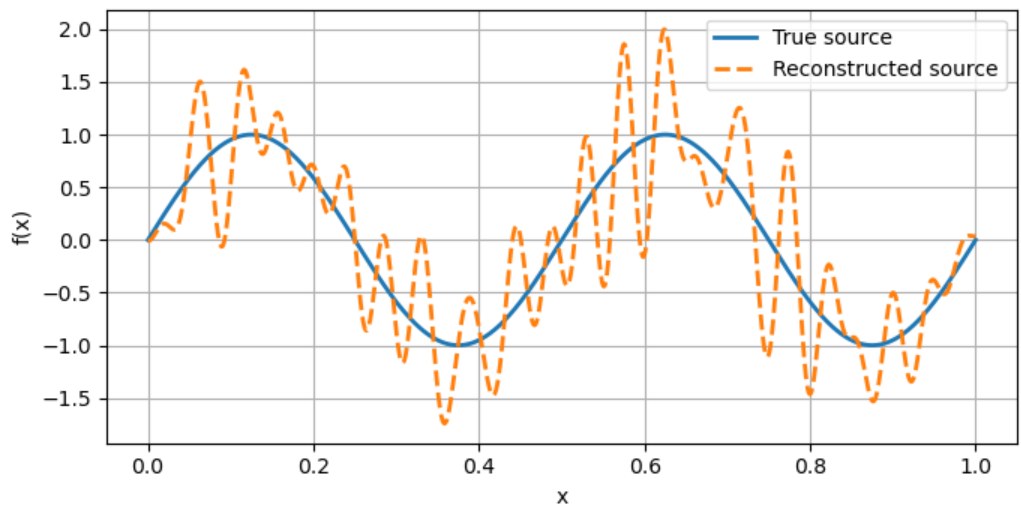} 
			\caption{Effect of large truncation parameter $M$
			}
			\label{fig:Ex1a_Reconst}
		\end{figure}
		%As mentioned in Remark \ref{Rmk-largeM}, large values of $M$ lead to instability in the regularization method. Figure \ref{fig:Ex1a_Reconst} shows that the reconstruction does not capture the oscillatory behavior of the source function when $M=50.$ 
		
\begin{figure}[H]
			\centering
			\includegraphics[scale=0.5]{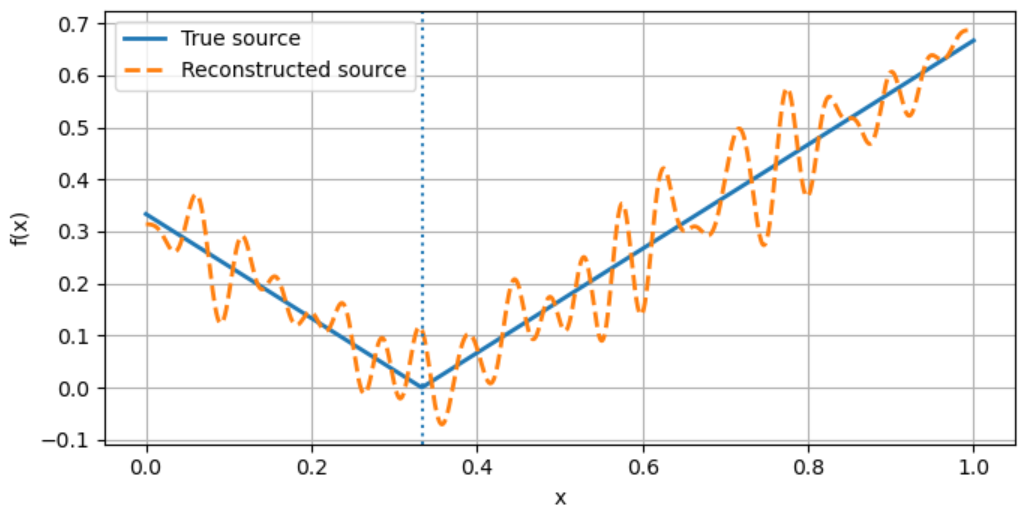} 
			\caption{Effect of large truncation parameter $M$
			}
			\label{fig:Ex2a_Reconst}
		\end{figure}

		Similarly, we choose the parameters $\alpha=1.5, \beta=0.75, \theta=1, M=50$ and $n=5000$ for the source function $f(x)=|x-1/3|.$ Again, this choice is deliberate to ensure that the  condition $M^{2\alpha+1}=o(n)$ does not hold. Expectedly, the reconstructed source does not closely match the true source due to large expected errors as shown in Figure \ref{fig:Ex2a_Reconst}.
		
		%\section{Conclusion}
		Overall, the numerical experiments demonstrate that the proposed spectral estimator successfully reconstructs the unknown source from noisy final-time observations in a space-time fractional diffusion model. The reconstruction remains stable in the presence of measurement noise, and the observed convergence behavior agrees closely with the theoretical error analysis.
		%Furthermore, the adaptive choice $M= \bigl\lfloor n^{1/(1+2\alpha+2\theta)} \bigr\rfloor$ provides an effective balance between bias and variance and achieves the convergence rate predicted by Remark 2.2. 
		%These results confirm the practical applicability of the regularized Fourier approach for inverse source problems governed by fractional diffusion equations.
		
		\vspace{0.5cm}
		
	\section{Conclusion}
	We have studied an inverse source problem for the space-time fractional diffusion with discrete data. We have applied the trigonometric method in nonparametric regression to regularize the ill-posed solution. Finally, we have provided some numerical examples to verify the theoretical results. Our findings confirm the practical applicability of the regularized Fourier approach for inverse source problems governed by fractional diffusion equations.

		\newpage
		\section{Appendix}
		We include in this section the proof of the ill-posedness of the solution to our inverse source problem.
		
		\begin{proof} [Proof of Proposition \ref{ProdPhi}] Let \[ u_T(x)=u(T,x) = \sum_{p=0}^{\infty}u_p\phi_p(x), \qquad f(x) = \sum_{p=0}^{\infty}f_p\phi_p(x), \] 
			where 
			\[ u_p=\langle u_T,\phi_p\rangle, \qquad f_p=\langle f,\phi_p\rangle . \] 
			By \eqref{InF}, 
			$ u_p=A_p f_p, $
			where 
			$ A_p = \int_0^T (T-s)^{\beta-1} E_{\beta,\beta} \!\Big( -\pi^\alpha p^\alpha (T-s)^\beta \Big) R(s)\,ds. $ 
			Hence $ K\phi_p=A_p\phi_p.$ 
			Using Lemma~\ref{lm:1}, we obtain \[ \frac{R_0[1-E_\beta(-T^\beta)]} {\pi^\alpha p^\alpha} \le A_p \le \frac{\|R\|_\infty} {\pi^\alpha p^\alpha}. \] 
			Therefore $ A_p=O(p^{-\alpha}) \quad \text{as}\ p\to\infty, $ and consequently $ A_p\to0 \quad \text{as}\ p\to\infty. $ 
			
		\begin{flushleft}
			\textbf{	We claim that $K$ is compact on $L^2(D)$:}
		\end{flushleft}
			
			Recall first that   $\{\phi_p\}_{p\ge0}$ is an orthonormal set of eigenfunctions of the forward operator $K$. For each $N\in\mathbb N$, define the finite-rank operator
			\[
			K_Nf
			=
			\sum_{p=0}^{N}
			A_p\langle f,\phi_p\rangle \phi_p .
			\]
			Clearly the range of $K_N$ is contained in the finite-dimensional space
			$
			\operatorname{span}
			\{\phi_0,\phi_1,\ldots,\phi_N\},
			$
			hence $K_N$ is compact.
			
			Next, let $f\in L^2(D)$ satisfy
			$\|f\|_{L^2(D)}\le 1$.
			Using  the Parseval's identity we have ,
			\[
			\|(K-K_N)f\|_{L^2(D)}^2=
			\sum_{p=N+1}^{\infty}
			A_p^2
			|\langle f,\phi_p\rangle|^2 .
			\]
			Since
			$
			A_p^2
			\le
			\sup_{q>N}A_q^2,
			$
			we obtain
			$
			\|(K-K_N)f\|_{L^2(D)}^2
			\le
			\Big(
			\sup_{q>N}A_q^2
			\Big)
			\sum_{p=N+1}^{\infty}
			|\langle f,\phi_p\rangle|^2.
			$
			
			Applying Parseval's identity once more, we get
			$
			\sum_{p=N+1}^{\infty}
			|\langle f,\phi_p\rangle|^2
			\le
			\|f\|_{L^2(D)}^2
			\le 1,
			$
			and therefore
			$
			\|(K-K_N)f\|_{L^2(D)}
			\le
			\sup_{q>N}A_q.
			$
			Taking the supremum over all
			$\|f\|_{L^2(D)}\le 1$ yields
			$
			\|K-K_N\|
			\le
			\sup_{q>N}A_q .
			$
			Since $A_q\to0 \quad \text{as}\ q\to\infty$, it follows that	
			$
			\|K-K_N\|
			\to 0
			\quad \text{as } N\to\infty.
			$
			Thus $K$ is the operator-norm limit of finite-rank operators and
			hence is compact. Moreover,
			$
			K^{-1}\phi_p=A_p^{-1}\phi_p.
			$
			
			Using the upper bound in Lemma~\ref{lm:1},
			$
			A_p
			\le
			\frac{
				R_\infty
			}
			{\pi^\alpha p^\alpha},
			$
			which implies that
			$
			A_p^{-1}
			\ge
			\frac{\pi^\alpha p^\alpha}
			{R_\infty}.
			$
			Hence
			\[
			\|K^{-1}\phi_p\|_{L^2(D)}
			=
			A_p^{-1}
			\to\infty, \ \ \mathrm{as} \ \  p\to\infty .
			\]
			
			Therefore $K^{-1}$ is unbounded, and the inverse source problem is
			ill-posed in the sense of Hadamard.
			
			%To demonstrate instability, define \[ \delta_m = m^{-\alpha/2}\phi_m . \] Since $\|\phi_m\|_{L^2(D)}=1$, we have \[ \|\delta_m\|_{L^2(D)} = m^{-\alpha/2} \longrightarrow0. \] On the other hand, \[ K^{-1}\delta_m = m^{-\alpha/2}A_m^{-1}\phi_m . \] Using the estimate above, \[ \|K^{-1}\delta_m\|_{L^2(D)} = m^{-\alpha/2}A_m^{-1} \ge \frac{\pi^\alpha}{\|R\|_\infty} m^{\alpha/2}. \] Since $\alpha>0$, \[ m^{\alpha/2}\to\infty, \] and therefore \[ \|K^{-1}\delta_m\|_{L^2(D)} \to\infty. \] Thus arbitrarily small perturbations in the terminal data may produce arbitrarily large errors in the reconstructed source. The proof is complete.
			
		\end{proof}
		%\section*{Acklowledgements}
		%The authors sincerely thank the editor and the referees for many useful comments and suggestions that have helped improve the quality of this paper.
		%During the preparation of this work, the authors used Microsoft Copilot and OpenAI ChatGPT to help write and run the Python code for the numerical experiments in Section 4. After using this tool, the authors reviewed and  verified the numerical results, and take full responsibility for this publication. The tool is not listed as an author.
	%	\section*{Funding}
		%The authors have no funding to report.
		%\section*{Data Availability Statement}
%	No empirical data were generated or analyzed in this study. The numerical results were obtained from synthetic data; the code used to
	%produce them is available from the corresponding author on reasonable request.
		%\section*{Conflicts of Interest}
			%The authors report there are no conflicts of  interests to declare.

		%\vspace{5cm}
		%\newpage
		\Addresses
		
	\end{document}